\documentclass[11pt]{article}
\usepackage{amsmath,amssymb,amsthm}
\usepackage[a4paper,margin=25mm]{geometry}

\newtheorem{theorem}{Theorem}
\newtheorem{corollary}{Corollary}

\usepackage{graphicx}

\begin{document}
\begin{center}
{\bf  \Large On the Successive Removal of \v{S}olt\'{e}s Vertices}

\

{\large Andrey A. Dobrynin}

\vspace{2mm}

\textit{Sobolev Institute of Mathematics, Siberian Branch of the \\
Russian Academy of Sciences, Novosibirsk, 630090, Russia}

{\rm dobr@math.nsc.ru}

\end{center}

\vspace{2mm}

\noindent
\begin{abstract}
\noindent
The Wiener index of a connected graph is the sum of distances over all unordered pairs
of its vertices. We prove that for every positive integer $k$ there exists a connected graph
$G$ with a set of $k$ vertices that can be removed one by one in any order, 
so that every resulting graph is connected and has the same Wiener index as $G$.\\[2mm]
\end{abstract}

\section{Introduction}

In this paper, all graphs are finite and  simple.
For a connected graph $G$ and vertices $u,v\in V(G)$,
let $d_G(u,v)$ be the length of a shortest path joining them. 
The simple path and cycle of order $n$ are denoted by $P_n$ and $C_n$, respectively.
The transmission of a vertex $v$ is the sum of distances from $v$ to all the other
vertices of $G$, $\operatorname{Tr}_G(v)=\sum_{u\in V(G)}d_G(v,u)$. 
The Wiener index of a connected graph $G$ is a graph invariant defined as the sum 
of distances over all unordered pairs of vertices in $G$. Thus
$$
W(G)=\sum_{\{u,v\}\subseteq V(G)}d_G(u,v)
=\frac12\sum_{v\in V(G)}\operatorname{Tr}_G(v).
$$

Introduced in the study of molecular structure \cite{Wiener}, the Wiener index has since played a significant role in graph theory and its applications 
\cite{DobryninEntringerGutman, DobryninGutmanKlavzarZigert, KnorSkrekovskiTepeh2016, KnorSkrekovskiTepeh2024, Trinajstic1992}.
Removing a vertex from a graph  has two competing effects on this index: all distances involving that vertex disappear, while some distances between the remaining vertices may increase.
A vertex $v\in V(G)$ is called a \v{S}olt\'{e}s vertex if $G-v$ is connected and $W(G-v)=W(G)$.
The question of whether the Wiener index can be preserved upon the removal of any single vertex was posed in 
\cite{Soltes}, 
where $C_{11}$ was given as an example. 
Graphs with this property are called \v{S}olt\'{e}s graphs, and $C_{11}$ remains the only known example.
Subsequent work has studied graphs in which the Wiener index is preserved 
upon the removal of particular vertices, including constructions in the classes of
unicyclic, cactus, cubic, and regular graphs 
\cite{BasicKnorSkrekovski, BokJedlickovaMaxova2019, BokJedlickovaMaxova2021, Dobrynin2023, KnorMajstorovicSkrekovskiAMC, KnorMajstorovicSkrekovskiDAM}.
Other results concern graphs in which a substantial proportion of vertices are \v{S}olt\'{e}s vertices 
\cite{AkhmejanovaEtAl,BasicKnorSkrekovski,Cambie2026,DobryninVorobev}. 
A graph in which two thirds of the vertices are \v{S}olt\'{e}s vertices was first constructed in \cite{AkhmejanovaEtAl};
 further examples appear in \cite{Cambie2026}.
The problem of preserving the Wiener index upon deleting a set of at least two vertices was posed in
\cite{KnorMajstorovicSkrekovskiAMC}; for every prescribed size of the set, infinitely many examples were subsequently constructed in
\cite{HuZhuWuShaoFahad2021}.

A sequence of vertex removals imposes a further requirement. A vertex whose removal preserves the Wiener index of $G$ need not retain this property after other vertices have been deleted: both its transmission and the distances among the surviving vertices may have changed. We ask whether the Wiener index can nevertheless remain constant throughout an arbitrarily long sequence of removals. We answer this question affirmatively by means of an explicit construction. 
The graph is obtained from copies of a cycle by identifying one vertex of each copy, and pendant vertices are attached to the resulting vertex.
In each copy, a vertex is selected so that the common vertex has the same transmission in the cycle and in the path obtained by removing the selected vertex.
The number of pendant vertices is then chosen to ensure that each removal preserves the Wiener index. The selected vertices can be removed in any order.

\section{Main result}

The following theorem gives an affirmative answer to the question posed in the introduction.

\begin{theorem}  \label{thm:main}
For every positive integer $k$, there exist a connected graph $G$ and distinct vertices $v_1,\ldots,v_k$ 
of $G$ such that the graph $G-v_1-v_2-\cdots-v_i$ is connected for every $1 \le i \le k$, and
$$
W(G)=W(G-v_1)=W(G-v_1-v_2)=\cdots=W(G-v_1-v_2-\cdots-v_k).
$$
\end{theorem}

For each prescribed $k$, the construction gives a graph $G$ with $K\ge k$ selected vertices $v_1,\ldots,v_K$.
Removing all $K$ vertices leaves a tree.

\begin{corollary} \label{cor:arbitrary}
Let $S=\{v_1,\dots,v_k\}\subseteq V(G)$.
After removing any vertices of $S$, the remaining vertices of $S$ belong to one orbit of the automorphism group of the resulting graph. Consequently, the vertices of $S$ can be removed in any order, and the Wiener index is preserved after every removal.
\end{corollary}

By analogy with \v{S}olt\'{e}s vertices, a set $S\subseteq V(G)$ is called a \v{S}olt\'{e}s set if $G-S$ is connected 
and $W(G-S)=W(G)$. Such sets of arbitrarily large cardinality were constructed in
\cite{HuZhuWuShaoFahad2021}. Corollary~\ref{cor:arbitrary} yields a stronger conclusion: for every positive integer $k$, 
there are a graph $G$ and a \v{S}olt\'{e}s set $S$ of cardinality $k$ such that $G-X$ is connected and  $W(G-X)=W(G)$ for every $X\subseteq S$.

Reversing the removal sequence in the construction of Theorem~\ref{thm:main}  yields the following consequence.

\begin{corollary}  \label{cor:reversing}
For every positive integer $k$, there exist a tree $T$ and connected graphs $T=H_0,H_1,\ldots,H_k$ 
such that $H_i$ is obtained from $H_{i-1}$ by adding one vertex and $W(H_i)=W(T)$ for $i=1,\ldots,k$.
The vertices may be added in any order.
\end{corollary}

%By Corollary~\ref{cor:arbitrary} the vertices $v_1,\dots,v_K$ may be removed in any order, 
%hence the reverse additions may be made in any order.

\section{Construction of the graph} \label{section3}

\begin{figure}[h]
\centering
\includegraphics[width=\textwidth]{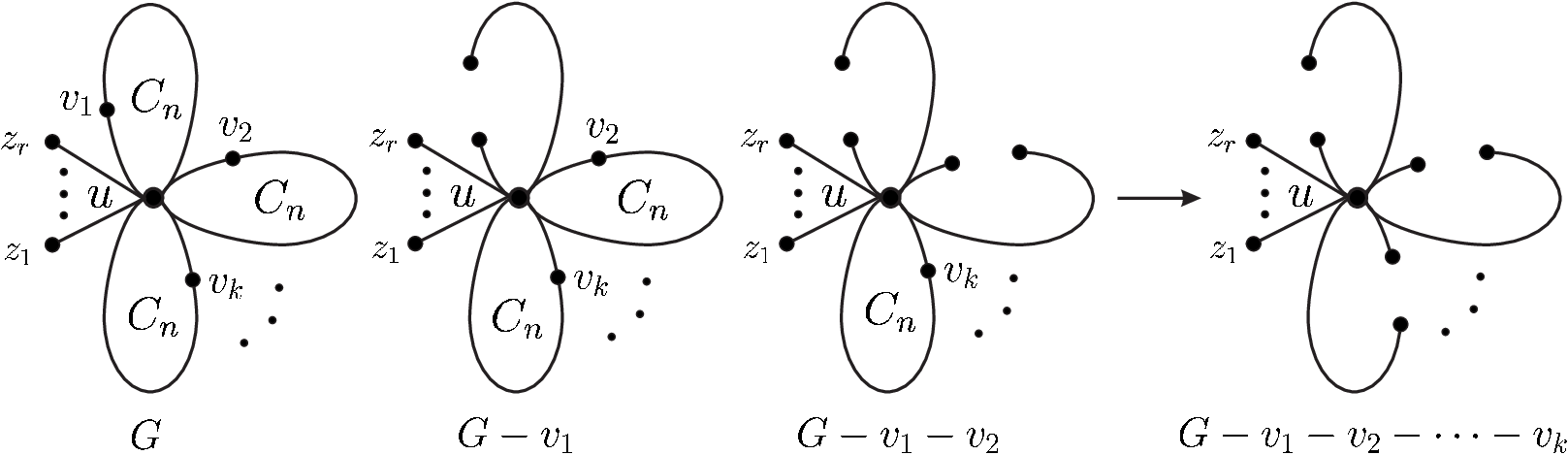}
\caption{Successive removal of vertices $v_1,\ldots,v_k$ from the graph $G$.}
\label{fig:construction}
\end{figure}

Let $k\ge1$ and $r\ge0$ be integers, and let $n\ge4$ be even.
In this section, we describe the graph $G=G(k,n,r)$ used in the proof of Theorem~\ref{thm:main}.  
The graph $G$ is obtained from $k$ copies of the cycle $C_n$ by identifying one vertex of each copy with a single vertex $u$ and attaching $r$ pendant vertices $z_1,\dots,z_r$ to $u$. 
Removing one vertex other than $u$ from each cycle in turn preserves connectivity at every step and yields a tree after the final removal, as illustrated in Fig.~\ref{fig:construction}.

We now specify the vertices to be removed.
Denote the $k$ copies of $C_n$ in $G$ by $C_n^{(1)},\ldots,C_n^{(k)}$.
For $i=1,\ldots,k$, choose a vertex $v_i$ in $C_n^{(i)}$ such that $d_{C_n^{(i)}}(u,v_i)=b$, where $1\le b\le n/2$.
For every pair $i, j$, there is an automorphism of $G$ that fixes $u$ and maps $v_i$ to $v_j$. 
Let 
$$
G_0=G,\ \ G_j=G_{j-1}-v_j \text{ and } \Delta_j=W(G_{j-1})-W(G_j) \text{ for } 1\le j\le k.
$$
Our goal is to find conditions on $n$, $b$, $r$ under which
$$
\Delta_1=\Delta_2=\cdots=\Delta_k=0.
$$

\section{The change in the Wiener index} \label{section4}

Denote by $s_n$ the transmission of $u$ in $C_n$,  
$s_n=\operatorname{Tr}_{C_n}(u)= n^2/4$ as $n$ is even.
Removing $v_j$ from $C_n^{(j)}$ leaves two paths $P_b$ and $P_{n-b}$ with common endpoint $u$.
The transmission of $u$ in the remaining part of this cycle is
\begin{equation}
S_n=
\operatorname{Tr}_{C_n^{(j)}-v_j}(u)
 = \operatorname{Tr}_{P_b}(u)+\operatorname{Tr}_{P_{n-b}}(u)  
= \frac{b(b-1)}{2}+\frac{(n-b-1)(n-b)}{2}.
\label{eq:Snh}
\end{equation}

Suppose that $j-1$ copies of $C_n$ have already been modified,
i.e., their selected vertices have been removed,
and that $v_j$ is to be removed from $C_n^{(j)}$.
Let $U_j=V(G_{j-1})\setminus V(C_n^{(j)})$ and $N_j=|U_j|$. Then
$$
N_j=(j-1)(n-2)+(k-j)(n-1)+r.
$$
Let $T_j$ be the sum of the distances from $u$ to the vertices of $U_j$ in $G_{j-1}$. 
The $j-1$ already modified copies each contribute $S_n$, the $k-j$ 
not yet modified copies each contribute $s_n$, and the pendant vertices contribute $r$. 
Hence
\begin{equation}
T_j=(j-1)S_n+(k-j)s_n+r.
\label{eq:Tj}
\end{equation}

Apart from the disappearance of all distances from $v_j$, 
changes may occur only for two sets of vertex pairs: pairs of remaining vertices of $C_n^{(j)}$, and pairs consisting of a remaining vertex of $C_n^{(j)}$ and a vertex outside this cycle. Distances between two vertices outside $C_n^{(j)}$ remain unchanged. 
Accordingly, we compute the following three quantities separately: the transmission of $v_j$ and the changes for the two sets of pairs.
The transmission of $v_j$ in $G_{j-1}$ is
\begin{align*}
\operatorname{Tr}_{G_{j-1}}(v_j)={}&\sum_{v\in V(C_n^{(j)})}d_{G_{j-1}}(v_j,v)
+\sum_{v\in U_j}[d_{G_{j-1}}(v_j,u)+d_{G_{j-1}}(u,v)] \\
={}&s_n+N_jb+T_j.
\end{align*}

Since $C_n^{(j)}-v_j$ is the path $P_{n-1}$, the contribution from pairs of remaining vertices of this cycle changes by
$$
I_j = W(P_{n-1})-\bigl(W(C_n)-s_n\bigr).
$$
For a remaining vertex of $C_n^{(j)}-v_j$ and a vertex of $U_j$, every shortest path passes through $u$.
The sum of the distances from $u$ to the remaining vertices of this cycle changes from $s_n-b$ 
(the term $b$ for $v_j$ is lost) to $S_n$.
Hence the increase for all these pairs is
$$
M_j = N_j(S_n-s_n+b).
$$

Since $\Delta_j=W(G_{j-1})-W(G_j)$, the removal of $v_j$ deletes 
the distances counted by $\operatorname{Tr}_{G_{j-1}}(v_j)$ and increases the remaining ones by $I_j+M_j$. 
Hence
$$\Delta_j=\operatorname{Tr}_{G_{j-1}}(v_j)-I_j-M_j.$$
Substituting the expressions above, we obtain
\begin{align*}
\Delta_j={}&s_n+N_jb+T_j-\left[W(P_{n-1})-W(C_n)+s_n\right]-N_j(S_n-s_n+b).
\end{align*}
The terms containing $b$ cancel, and
\begin{equation}
\Delta_j=D_n+T_j+N_j(s_n-S_n),
\label{eq:deltaj}
\end{equation}
where 
$\displaystyle D_n=W(C_n)-W(P_{n-1}) = \frac{n^3}{8}-\dbinom{n}{3}=-\frac{n(n^2-12n+8)}{24}$.

\section{Stationarity and parametrization} 

To make $T_j$ in \eqref{eq:Tj} independent of $j$ and to eliminate the term $N_j(s_n-S_n)$  from formula~\eqref{eq:deltaj},
 we impose the condition
\begin{equation}
S_n=s_n.
\label{eq:stationary}
\end{equation}

Under this condition, each of the $j-1$ paths and each of the $k-j$ intact cycles contributes
$s_n$ to $T_j$. Hence \eqref{eq:Tj} gives $T_j=(k-1)s_n+r$, and the last term in \eqref{eq:deltaj} vanishes.
Therefore
\begin{equation}
\Delta_j=D_n+(k-1)s_n+r
\label{eq:deltastat}
\end{equation}
for $j=1,\ldots,k$,
and all removal differences vanish simultaneously if and only if 
\begin{equation}
r=-D_n-(k-1)s_n.
\label{eq:rcondition}
\end{equation}
It remains to choose integer parameters satisfying \eqref{eq:stationary} and \eqref{eq:rcondition}, with $r\ge0$ and $k$ arbitrarily large. To simplify this choice, we express $n,b,k,r$ in terms of a single integer parameter $t$.

Let $t\ge1$ be an integer and $K=3t^2-1$. We apply the construction of Section~\ref{section3}
 with 
\begin{equation}
k=K, \quad n=18t^2,\quad b=9t^2-3t,\quad r=6t^2.
\label{eq:parameters}
\end{equation}
These parameters satisfy $1\le b<n/2$ and $k,r\ge1$. We have $s_n=81t^4$, and \eqref{eq:Snh} gives
$$
S_n=\frac{(9t^2-3t)(9t^2-3t-1)}2+
\frac{(9t^2+3t-1)(9t^2+3t)}2=81t^4.
$$
Hence $S_n=s_n$, as required. We have 
$D_n=-243t^6+162t^4-6t^2$ and $(k-1)s_n=(3t^2-2)\cdot 81t^4$.
Substituting these expressions into \eqref{eq:deltastat}, we obtain
\begin{align*}
\Delta_j={}&-243t^6+162t^4-6t^2+(3t^2-2)81t^4+6t^2=0.
\end{align*}
Now let $k$ be an arbitrary positive integer. Choose $t$ with $K=3t^2-1\ge k$. Then 
$$
W(G_0)=W(G_1)=\cdots=W(G_K).$$
Thus the first $k$ removals preserve the Wiener index.
This proves Theorem~\ref{thm:main}.

Let $S$ be any $k$-element subset of $\{v_1,\ldots,v_K\}$, and let $X\subseteq S$ be the set of vertices already removed. For any two distinct vertices $v_i,v_j\in S\setminus X$, there is an automorphism of $G-X$ that interchanges $C_n^{(i)}$ and $C_n^{(j)}$, maps $v_i$ to $v_j$, and fixes every vertex outside these two cycles.
Hence all vertices in $S \setminus X$ lie in the same orbit of $\operatorname{Aut}(G-X)$.
For any order of removal, the graph obtained after $j-1$ removals is isomorphic to $G_{j-1}$ by 
an isomorphism mapping the vertex to be removed to $v_j$.  The same calculation therefore applies. 
This proves Corollary~\ref{cor:arbitrary}. 

The reverse of the removal sequence $v_1,\dots,v_K$ begins with the tree $G-v_1-\cdots-v_K$ and consists of $K$ vertex additions, each preserving the Wiener index. By the proof of Corollary~\ref{cor:arbitrary}, the vertices $v_1,\dots,v_K$ may be removed in any order, so the reverse additions may be made in any order. Its first $k$ steps give $H_0,\dots,H_k$ with $H_0=G-v_1-\cdots-v_K$. This proves Corollary~\ref{cor:reversing}.

The order of the graph $G$ is $|V(G)|=1+K(n-1)+r=54t^4-15t^2+2=6K^2+7K+3$. Thus it is quadratic in the length $K$ of the removal sequence $v_1,\dots,v_K$.

\section{The Wiener index and numerical examples}

To derive an expression for the Wiener index of $G$, consider a graph $H$ obtained from 
connected graphs $B_1,\ldots,B_p$ by identifying one vertex of each graph into a single vertex $u$.
Let
$$
n_i=|V(B_i)|-1,\ \  T_i=\operatorname{Tr}_{B_i}(u),\ \  N=\sum_{i=1}^{p}n_i.
$$

For $i\ne j$,
every path joining $v\in V(B_i)\setminus\{u\}$ and $w\in V(B_j)\setminus\{u\}$ passes 
through $u$. Hence $d_H(v,w)=d_H(v,u)+d_H(u,w)$ and
$$
\sum_{v\in V(B_i) \setminus \{u\}} \sum_{w\in V(B_j)\setminus \{u\}} d_H(v,w) = \sum_{v\in V(B_i)\setminus \{u\}} 
\sum_{w\in V(B_j)\setminus \{u\}} [d_H(v,u)+d_H(u,w)]= n_jT_i+n_iT_j. 
$$

Adding the contributions from pairs of vertices in the same subgraph and in different subgraphs, we obtain
\begin{equation}
\begin{aligned}
W(H)
&=\sum_{i=1}^{p}W(B_i)
  +\sum_{1\le i<j\le p}(n_jT_i+n_iT_j)
=\sum_{i=1}^{p}W(B_i)
  +\sum_{i=1}^{p}T_i
   \left(\sum_{j=1}^{i-1}n_j+\sum_{j=i+1}^{p}n_j\right)\\
&=\sum_{i=1}^{p}W(B_i)
  +\sum_{i=1}^{p}(N-n_i)T_i.
\end{aligned}
\label{eq:blockW}
\end{equation}

Applying equality \eqref{eq:blockW} to $G$, we get 
\begin{equation}
W(G)=kW(C_n)+k(N-n+1)s_n+rN,
\label{eq:WG}
\end{equation}
where $N=k(n-1)+r=|V(G)\setminus\{u\}|$. 
Indeed, each of the $r$ pendant edges forms a block $K_2$ with $W(K_2)=1$ and $n_i=T_i=1$, 
so it contributes $1+(N-1)=N$ to \eqref{eq:blockW}.
Substituting \eqref{eq:parameters} and $W(C_n)=ns_n/2$ into \eqref{eq:WG}, we obtain
\begin{equation}
W(G)=13122t^{10}-10206t^8+2754t^6-252t^4+6t^2.
\label{eq:WinT}
\end{equation}
Table~\ref{tab:parameters} lists the parameter sets for the first seven values of $t$.
For each graph in the table, the Wiener index was computed directly by a computer program before the first removal and after every successive removal. In every case, the value remained unchanged and agreed with \eqref{eq:WinT}.
For instance, for $t=1$, the graph $G$ is obtained from two copies of $C_{18}$ by identifying one vertex of each copy with $u$
and attaching six pendant vertices to $u$. It has $41$ vertices, and the chosen vertex in each cycle is at distance $6$ from $u$.
Direct computation gives
$W(G)=W(G-v_1)=W(G-v_1-v_2)=5424$.

\begin{table}[ht]
\centering
\caption{Parameters and Wiener indices for small $t$.}
\label{tab:parameters}
\smallskip
\begin{tabular}{c|r|r|r|r|r|r}
\hline
$t$&$n$&$b$&$k$&$r$&$|V(G)|$&$W(G)$\\
\hline
1&18&6&2&6&41&5424\\
2&72&30&11&24&806&10996440\\
3&162&72&26&54&4241&709866720\\
4&288&132&47&96&13586&13101769824\\
5&450&210&74&150&33377&124200686400\\
6&648&306&107&216&69446&776423164824\\
7&882&420&146&294&128921&3648128058960\\
\hline
\end{tabular}
\end{table}

\section*{Conclusion}

For every positive integer $k$, we construct a connected graph with a set of $k$ vertices that can be removed one by one in any order, with the Wiener index preserved at every step. In the construction used to prove Theorem~\ref{thm:main}, the full removal sequence ends with a tree. Reversing it yields arbitrarily long sequences of vertex additions in which every addition preserves the Wiener index. The number of vertices of the initial graph is quadratic in the length of this sequence.

The construction can be modified as follows. Let $F$ be a connected graph with two distinct vertices $u$ and $a$. Take $k$ copies of $F$, identify them at $u$, and attach $r$ pendant vertices to the common vertex. In the $i$th copy of $F$, denote the vertex $a$ by $a_i$, attach a cycle $C_n$ by identifying one of its vertices with $a_i$, and select on this cycle a vertex $v_i$ at distance $b$ from $a_i$. 
Removing $v_i$ preserves the sum of the distances from $u$ to the vertices of the attached 
cycle if $S_n-s_n=d_F(u,a)$, where $s_n$ and $S_n$ are defined as in Section~\ref{section4} with $a_i$ in place of $u$.
This condition replaces \eqref{eq:stationary}.

\section*{Acknowledgements}

This work is supported by the state contract of the Sobolev Institute of Mathematics (project number FWNF-2026-0011).

\section*{Declaration of generative AI use}

ChatGPT (OpenAI) was used to assist with mathematical discussions and
computational checks. The author reviewed and revised the material and
takes full responsibility for the final content.

\end{document}